\documentclass[12pt,article]{amsart}

\usepackage[margin=2.5cm]{geometry} 

\usepackage{graphicx} 
\usepackage[utf8]{inputenc}
\usepackage[english]{babel}
\usepackage[T1]{fontenc}
\usepackage{amssymb}
\usepackage{mathtools}
\usepackage{amsfonts}
\usepackage{tikz}
\usepackage{tikz-cd}
\usepackage{amsmath}
\usepackage{amsthm}
\usepackage{mathrsfs}
\usepackage{changepage}
\graphicspath{{images/}}
\usepackage{fancyhdr}
\usepackage{csquotes}

\usepackage[backend=biber, sortcites=true, maxbibnames=50]{biblatex}
\usepackage{hyperref}
\hypersetup{
	colorlinks=true,
	linkcolor=blue,
	citecolor=blue,
	urlcolor=blue,
	pdftitle={}
}

\DeclareMathOperator{\diam}{diam}

\newtheorem{Theorem}{Theorem}  
\newtheorem{cor}[Theorem]{Corollary}  

\theoremstyle{plain}
\newtheorem{thm}{Theorem}
\newtheorem{lemma}[thm]{Lemma}
\newtheorem{corollary}[thm]{Corollary}

\newtheorem{prop}[thm]{Proposition}

\newtheorem*{claim*}{Claim}

\theoremstyle{definition}
\newtheorem{definition}[thm]{Definition}

\newtheorem{remark}[thm]{Remark}
\newtheorem{exmp}[thm]{Example}

\numberwithin{equation}{section}
\numberwithin{thm}{section}

\usepackage{setspace}

\theoremstyle{remark}

\title{Cell-Like Maps, Homology Manifolds, and Positive Scalar Curvature}
\author{Mohammad Alattar, Victoria Pelayo Alvaredo}
\address[Alattar]{Department of Pure Mathematics
and Mathematical Statistics\\
University of Cambridge\\
Centre for Mathematical Sciences\\
Wilberforce Road\\
Cambridge CB3 0WB\\
United Kingdom\\}
\email{\href{mailto:maa254@cam.ac.uk}{maa254@cam.ac.uk}}

\address[Pelayo Alvaredo]{Departamento de Matemáticas\\Universidad  Aut\'onoma de Madrid\\Madrid\\Spain}  \email{\href{mailto:victoria.pelayo@uam.es}{victoria.pelayo@uam.es}}

\date{\today}

\begin{document}

\begin{abstract}
The purpose of this paper is to understand the structure of non-ANR limits of closed metric $n$-manifolds with a uniform contractibility function. We begin by proving a conjecture of Moore in complete generality. As a consequence, we see that certain homology manifolds with infinite covering dimension but finite cohomological dimension cannot appear as  endpoints of  paths consisting of closed $n$-manifolds with a common contractibility function. The new idea is a method to convert certain cobordisms to controlled cobordisms over non-ANR spaces in a way that avoids the use of Siebenmann's cell-like approximation theorem or Edward's approximation theorem. Next, we inquire when homology manifolds appear as non-collapsed limits of fixed manifolds with simultaneously a uniform contractibility function, positive scalar curvature, and uniform lower volume bound. In that direction, we obtain a complete refinement to the results of Ferry and Okun  when the resolving manifold is a sphere. We give applications to homology spheres, and homology manifolds with infinite covering dimension but finite cohomological dimension. As expected, one cannot improve these results to other (traditional) curvature notions. Next, we extend Moore's theorem to the equivariant setting; thereby providing a new method for constructing examples of spaces that can be approximated in the equivariant Gromov--Hausdorff topology. Along the way, we also provide a method for  constructing equivariant cell-like maps.

\end{abstract}
\subjclass[2020]{53C23, 57P05, 57P99}
	\keywords{equivariant Gromov--Hausdorff convergence,  cell-like, Gromov-Hausdorff, Cohomological dimension, Positive scalar curvature, Limits}

\maketitle

\section{Introduction}

In 1990, Grove-Petersen-Wu established a powerful finiteness theorem \cite{Grove-Petersen-Wu-erratum,GPW}. In particular, they showed that for any real number $k$, and positive numbers $D$ and $v$, the class of closed $n$-manifolds with sectional curvature bounded below by $k$,  diameter bounded above by $D$, and volume bounded below by $v$, contains at most finitely many homeomorphism types when $n\neq 3$. Subsequently, Perelman removed the $n\neq 3$ condition \cite{perelman1991alexandrov}. The main ingredient for their finiteness result was a stability theorem for a general class of manifolds;  they showed that if $\{M_i^n\}_{i=1}^{\infty}$ is a sequence consisting of closed $n$-dimensional manifolds with a uniform contractibility function $\rho$, and there exists a finite dimensional compactum $X$, for which $M_i^n\rightarrow_{GH}X$, then $X$ is an ANR homology manifold, and for all large $i,j$ $M_i$ is homeomorphic to $M_j$. Furthermore, Grove, Petersen and Wu showed that $X$ is resolvable, i.e., there exists a closed $n$-dimensional manifold M and a cell-like map $f\colon M\rightarrow X$. A homology manifold that is a cell-like image of a manifold is referred to as a resolvable homology manifold. Recall,  not all ANR homology manifolds are resolvable \cite{BryantFerryMioWeinberger,topofhommfldserratum}.

Shortly after, Moore \cite{Moore,Mooresthesis}  showed that if $\{M_i^n\}_{i=1}^{\infty}$ denotes a sequence of closed $n$-dimensional manifolds with a uniform contractibility function $\rho$, then $M_i^n$ can Gromov--Hausdorff converge to a space with infinite covering dimension, and finite cohomological dimension. Such spaces, which are Dranishnikov spaces \cite{DranishnikovII}, cannot be ANR's; see \cite[Theorem 3.1]{lytchak2026dimensioncatspaces}. Moore's result was a direct consequence of a more general theorem, which we state below. In what follows, $\mathcal{GH}$ will denote the Gromov--Hausdorff space consisting of isometry classes of compacta.

Moore's more general theorem asserts that if $M^n$ is a closed $n$-dimensional manifold and $f\colon M\rightarrow X$ is a cell-like map, then there exists a continuous path $\omega\colon  [0,1]\rightarrow \mathcal{G}\mathcal{H}$, such that $\omega(t)$ is homeomorphic to $M$ for all $0\leq t<1$,  $\omega(1)=(X,d)$ for some metric $d$ on $X$, and $\omega(t)$ have a common contractibility function $\rho$ for $0\leq t<1$. In \cite{Moore,Mooresthesis} Moore conjectured that the converse holds true. 

We settle this conjecture for all dimensions $n\geq 4$.

\begin{Theorem}[Moore's Conjecture]
\label{moore'sconjecture}
Let $\omega \colon [0,1]\rightarrow \mathrm{LGC}(n,\rho)$ be a path where $\omega(t)$ is a closed $n$-dimensional manifold for each $t<1$. If $n\geq 4$, then $\omega(1)$ is a cell-like image of $\omega(0)$.
\end{Theorem}
For the definition of $\mathrm{LGC}$, see Definition \ref{LGC-Condition}.
The proof is interesting in its own right as it provides a new method to convert certain cobordisms to controlled cobordisms using the theory of multivalued functions. In \cite{DFW}, Dranishnikov, Ferry and Weinberger, using tools from controlled surgery, showed that if $M_i^n$ are closed $n$-dimensional manifolds with a uniform contractibility function $\rho$, and $M_i^n\rightarrow_{GH}X$, then eventually approximating manifolds admit cell-like maps to a common control space. In our setting, we get the stronger conclusion that if the approximating manifolds are joined by a path, then all the approximating manifolds admit cell-like maps to the limiting space. Recently,  Alattar and Tadman provided two proofs of the Theorem, under the restriction that $\omega(1)$ is an ANR \cite{alattar-tadmanI}.

We now present some applications. To the best of the authors' knowledge, all previously known examples of closed homology manifolds with infinite covering dimension, but finite cohomological dimension, appeared as endpoints of paths  in $\mathrm{LGC}(n,\rho)$ space, where each point, except for  the final one,  was a closed $n$-dimensional manifold \cite{Moore,Mooresthesis}. In contrast, our next corollary shows that in general this is not the case: not every such homology manifold appears as an endpoint.

\begin{cor}
There exists a closed homology manifold $X$ that has infinite covering dimension, and finite cohomological dimension, such that, fixing any metric $d$ on $X$, there does not exist a path $\omega \colon [0,1]\rightarrow \mathrm{LGC}(n,\rho)$ such that $\omega(t)$ is a closed $n$-manifold for each $t<1$ and such that $\omega(1)=(X,d)$.
\end{cor}

In \cite[p. 1336-1337]{LimitsofPolyhedraFerry}, Ferry constructs a closed homology manifold with finite cohomological dimension  that does not admit a resolution. Taking such a space as our $X$, we obtain the corollary.

Moore's theorem shows that a cell-like map can be understood geometrically as limits of continuous deformations of manifolds with a uniform contractibility function. Our main result demonstrates that the converse also holds. This yields the following corollary.
\begin{cor}
Let $X$ be a compactum. The following are equivalent.

\begin{enumerate}
    \item $X$ is a cell-like image of a closed $n$-dimensional manifold $M$.
    \item There exists a metric $d$ on $X$ and a continuous path $\omega\colon [0,1]\rightarrow \mathrm{LGC}(n,\rho)$, where $\omega(t)$ is a closed $n$-dimensional manifold for all $t<1$ and $\omega(1)=(X,d)$.
\end{enumerate}
\end{cor}

Note that in \cite{ferryfiniteness} Ferry established the finiteness of resolutions for Dranishnikov spaces. In particular,  given any topological space $X$, there are at most finitely many non-homeomorphic closed $n$-manifolds $n \neq 3$ that resolve $X$.

The implication $(1)\implies (2)$ of the corollary was shown by Moore in \cite{Moore}. The converse follows from our theorem. Moore's proof of $(1)\implies (2)$ rely purely on topological metrics. Shortly after,  Ferry and Okun refined Moore's theorem and obtained more geometric control \cite{ferryandborus}. In particular, they showed that if $M\rightarrow (X,d)$ is a cell-like map, where $M$ is a closed smooth $n$-manifold and $d$ is a geodesic metric on $X$, then there exists Riemannian metrics $g_i$ on $M$ so that $\{(M,g_i)\}_{i=1}^{\infty}$ admit a uniform contractibility function, such that $(M,g_i)\rightarrow_{GH}(X,d)$. Thus by using the work of Dranishnikov (see \cite{DranishnikovII}, \cite[p. 424]{dranishnikov-icm}), we have a cell-like map $f\colon \mathbb{S}^7\rightarrow X$, where $X$ is a compactum with infinite covering dimension. Thus by the result of Ferry-Okun, we see that there exists a sequence of Riemannian manifolds  $(\mathbb{S}^7,g_i)$ with a uniform contractibility function whose limit is infinite dimensional. By building on the work of Dranishnikov, Dydak and Walsh \cite{DydakandWalsh} showed that there exists a cell-like map $f\colon \mathbb{S}^5\rightarrow X$, where $X$ has infinite covering dimension; compare \cite[p. 1866]{ferryandborus}. We refer the interested reader to the textbook by Sakai  \cite{Sakai} for further details concerning cell-like maps.

In general, the result due to Ferry and Okun cannot be extended to incorporate curvature control. For example, if one fixes $\mathbb{S}^3$, and takes a Fox-Artin arc $\alpha$, then $\mathbb{S}^3/\alpha$ cannot appear as a Gromov--Hausdorff limit of $3$-dimensional manifolds with a uniform lower sectional curvature bound. In fact, it cannot appear as a collapsed limit of such spaces; indeed, otherwise $\mathbb{S}^3/\alpha$ would admit a metric making it into an Alexandrov space, which is impossible (cf. \cite{alattar-tadmanI}). More is true, $\mathbb{S}^3/\alpha$ cannot appear as a non-collapsed 3-dimensional Ricci-limit space, in view of the results by Topping and Simon \cite{simon-topping}. Note that Zhu \cite{zhu} showed that the class consisting of closed $3$-dimensional Riemannian manifolds admitting a uniform lower Ricci curvature bound, upper diameter bound, and uniform lower volume bound, admits  a uniform contractibility function.   Since the result of Ferry and Okun cannot be improved to yield sectional curvature or Ricci curvature control, in this paper, we inquire whether we can additionally obtain scalar curvature control. In particular, we present the following result.

\begin{Theorem}
\label{cell-like-images-of-spheres}

Fix $n\geq 4$. Let $f\colon \mathbb{S}^n\rightarrow X$ be a cell-like map. Let $d$ be a geodesic metric on $X$. Then there exists Riemannian metrics $g_i$ on $\mathbb{S}^n$ with 
\begin{enumerate}
    \item $\mathrm{scal}(g_i)>0$,
    \item uniform contractibility function $\rho$,
    \item uniform lower volume bound $v>0$,
\end{enumerate}
such that $$(\mathbb{S}^n,d_{g_i})\rightarrow_{GH} (X,d).$$ 
\end{Theorem}

Note that Topping and Chun Lee studied limits of spheres with positive scalar curvature \cite{topping-man-chun}, we will rely on their work. 

First, we want to emphasize the difficulties that arise when one tries to impose positive scalar curvature  with a uniform contractibility function under Gromov--Hausdorff convergence simultaneously. In \cite{fourlecturesonscalarcfurvature}, Gromov observed that any Riemannian $n$-manifold is a Gromov--Hausdorff limit of $n$-manifolds with positive scalar curvature. However, the approximating manifolds need not have a uniform contractibility function. In fact, Gromov's argument will never provide a uniform contractibility function. For a conceptual reason of this, consider $\mathbb{T}^3$, the $3$-Torus with the flat metric. By Gromov's observation, there exists a sequence of closed Riemannian $n$-manifolds $(M_i^3,g_i)$ such that $\mathrm{scal}(g_i)>0$  and $(M_i,g_i)\rightarrow_{GH}\mathbb{T}^3$. Assume  $\{(M_i,g_i)\}_{i=1}^{\infty}$ had a uniform contractibility function $\rho$. Then the $\alpha-$approximation theorem in dimension $3$ \cite{Jakobsche} (which holds modulo the $3$-dimensional Poincaré conjecture which was shown by Perelman) combined with Petersen's theorem \cite{petersenfinitenesstheoremformetricspaces} show that $\mathbb{T}^3$ must be homeomorphic to $M_i^3$ for all large $i$. Since in dimension $3$, any two smooth closed manifolds that are homeomorphic must be diffeomorphic (see for example \cite[p. 252-253]{moise}, \cite[Theorem 6.3]{munkres} and \cite[Corollary 1.18]{whitehead}), this implies that $\mathbb{T}^3$ admits a Riemannian metric with positive scalar curvature, which is impossible by a theorem due to Gromov and Lawson \cite[theorem A]{gromov-lawson}. As another example, there exists a sequence of Riemannian metrics on $\mathbb{S}^1\times \mathbb{S}^2$ with positive scalar curvature such that $(\mathbb{S}^1\times \mathbb{S}^2,g_i)\rightarrow_{GH} \mathbb{S}^3$ (cf.  \cite{basilio-kazaras-sormani}). Clearly, the sequence $\{(\mathbb{S}^1\times \mathbb{S}^2,d_{g_i})\}$ cannot admit a uniform contractibility function (the argument is the same as in the torus).

In addition, we can also illustrate the independence between  a uniform contractibility function and positive scalar curvature with the following example. Even when the limit space is a standard sphere we can not guarantee that the sequence of manifolds which approximates $\mathbb S^n$ has positive scalar curvature. To see this, consider an exotic sphere $\Sigma^n$ that does not admit a metric with positive scalar curvature \cite{hitchin}. By Ferry and Okun's results , one can easily find a sequence of Riemannian metrics $g_i$ on $\Sigma^n$ so that $\{(\Sigma,g_i)\}_{i=1}^{\infty}$ admits a uniform contractibility function, and such that $(\Sigma,g_i)\rightarrow_{GH} \mathbb{S}^n$.

As an application, we show that suspensions over homology spheres always appear as non-collapsed limits of spheres with positive scalar curvature and a uniform contractibility function. Note that if $X$ is a homology sphere with $\pi_1(X)\neq 0$ then $\mathrm{Susp}(X)$ is a homology manifold that is not a manifold.

\begin{Theorem}\label{thm:main.theorem}
Let $X^n$ be a homology sphere, with $n\geq 4$ and  $\pi_1(X)\neq 0$. Then for any geodesic metric $d$ on $\mathrm{Susp}(X)$, there exists Riemannian metrics $g_i$ on $\mathbb{S}^{n+1}$ with
    \begin{enumerate}
        \item $scal(g_i)> 0$,
        \item \label{item:contractibility.function} uniform contractibility function $\rho$,
        \item \label{item:lower.volume.bound} uniform lower volume bound $v > 0$,
         \item uniform upper diameter bound, \end{enumerate}
    such that 
    \[
    (\mathbb{S}^{n+1}, g_i) \to_{GH} (\mathrm{Susp}(X), d).
    \]
\end{Theorem}

Note that Kervaire  showed that homology spheres that are not simply connected, always exist in dimensions $n\geq 4$ and in abundance \cite{kervaire}. As a consequence of the work due to Bing \cite{bingII,Bing}, if $X$ is a homology sphere, then $\mathrm{Susp}(X)$ admits a geodesic metric. Lastly we note that in general, the uniform lower volume bound follows from the uniform contractibility function property (see \cite{gromov-filling-riemannian-manifolds} and main theorem in \cite{littletop-petersen-greene}), though we wish to emphasize these properties.

Furthermore, as a direct consequence of the proof of Theorem \ref{thm:main.theorem}, we are able to show that certain Dranishnikov spaces arise as limits of $7$-spheres with positive scalar curvature, uniform contractibility function, and uniform lower volume bound. Namely, the proof of the next corollary follows immediately from Theorem \ref{cell-like-images-of-spheres} combined with Dranishnikov's example that there exists a compactum $X$ with finite cohomological dimension, but infinite covering dimension and a cell-like map $f\colon \mathbb{S}^7\rightarrow X$. For further information and very nice references on such compacta and more, we refer the reader to the following references due to Dranishnikov \cite{dranishnikov-icm,  DranishnikovI,dranishnikov2005cohomologicaldimensiontheorycompact}.

\begin{cor}
There exists a compact homology manifold $X$ with infinite covering dimension, and finite cohomological dimension such that $X$ admits a geodesic distance $d$, for which there exists Riemannian metrics $g_i$  on $\mathbb{S}^7$ with positive scalar curvature, uniform contractibility function, uniform lower volume bound, and a uniform upper diameter bound, such that $(\mathbb{S}^7,g_i)\rightarrow_{GH}(X,d)$ .

\end{cor}

Note that by using the work of Dydak-Walsh \cite{DydakandWalsh}, one has a similar phenomenon for $\mathbb{S}^5$.

It is natural to try to see if these results are still true in an equivariant setting.  Cassorla \cite{cassorla} showed that given any compact length space $(X,d)$, one can find Riemannian surfaces $M_i^2$ that converge to $(X,d)$ in the Gromov--Hausdorff sense. At this level of this generality, one cannot hope to say more. To the best of the author's knowledge, there has not been an analogue result  of such approximations  in the equivariant case. Our first result provides such a theorem;  we extend Moore's work \cite{Moore} to the equivariant case. For further references concerning equivariant Gromov--Hausdorff convergence, we refer the reader to \cite{equivariant-stability-alattar,fukaya1986theory,metric-riemannian-geometry,hausdorff-convergence-fukaya,harvey2016equivariant,Rongs-handbook,núñezzimbrón2026noncollapsedeghconvergencedimension}.

\begin{Theorem}
\label{equivariant-moore}
Let $(X,d_{X})$ be a compact metric space and $G$ is a closed subgroup of $\mathrm{Isom}(X)$. Let $M$ be an $n$-dimensional closed manifold so that $G$ acts on $M$ effectively and by homeomorphisms. If $f\colon (M,G)\rightarrow (X,G)$ is a $G$-equivariant cell-like map, then there exists metrics $d_i$ on $M$, such that the action of $G$ on $(M,d_i)$ is isometric, moreover the sequence $(M,d_i)$ admits a uniform contractibility function, and $(M,d_i,G)\rightarrow_{eGH}(X,d_{X},G)$. 
\end{Theorem}

Before proceeding, we note that in what follows, we assume that the groups are acting via homeomorphisms. In Proposition \ref{equivariant-resolutions}, we will  provide a method to construct  isovariant equivariant cell-like maps, extending the work of Quinn \cite{obstructiontoresolutionofhomologymanifolds}.  Namely, such  equivariant cell-like maps always exist, and in abundance. 

Combining Theorem \ref{equivariant-moore} with Proposition \ref{equivariant-resolutions}, we get the following corollary. 

\begin{cor}
\label{equivariant-corollary}

Let $X$ be a compact connected ANR resolvable homology manifold of dimension $n\geq 4$. Let $G$ be any finite Lie group acting on $X $ effectively and with a single orbit type. Then there exists a metric $d_{X}$ on $X$, closed metric $n$-manifolds $(M_i^n,d_i)$ with uniform contractibility function $\rho$, such that $G$ acts on $(X,d_{X})$ isometrically, and $G$ acts on $(M_i^n,d_i)$ isometrically, such that $(M_i^n,G)\rightarrow_{eGH}(X,G)$.

\end{cor}

\textbf{Acknowledgements.} The authors are thankful  to Fernando-Galaz--García, Luis Guijarro and Lewis Tadman for several comments on an earlier version. 

V.\ Pelayo Alvaredo have been supported by the research grant PID2024-158664NB-C2 from  iciu/AEI/10.13039/501100011033/FEDER/UE, and V. Pelayo also has  the financial support from the FPI-grant PRE2022-103713 (Spain).

M. Alattar acknowledges support from the Department of Pure Mathematics and Mathematical Statistics (DPMMS) at the University of Cambridge, where he is currently a Research Associate.

\textit{AI Disclosure.} The ideas, strategies of the proofs and ideas of the results are due to the authors. However, the authors acknowledge the use of OpenAI's ChatGPT-6 for proof-reading, locating references, and asking it to identify gaps in our proofs in earlier versions. This paper does not contain any AI generated text. The authors used tikczd-editor to construct the commuting and almost commuting diagrams.

 \color{black}



\section{Preliminaries}
\subsection{Resolvable Homology Manifolds}
In this section, we will introduce some of the preliminaries surrounding the theory of homology manifolds. For informative and interesting references which survey the theory of homology manifolds, we refer the reader to \cite{homologymanifoldbookhegenbarthfriedrichandcavicchilo,survey-on-generalized-moore-problem}

\begin{definition}  \label{anr's} A metrizable space $X$ is an absolute neighborhood retract (ANR) if for every normal space $Z$, a closed subset $C$ of $Z$, any continuous map $f\colon C\rightarrow X$ extends to a continuous map $\tilde{f}\colon U\rightarrow X$, where $U$ is a neighborhood of $C$ in $Z$.
 
\end{definition}

\begin{definition}
\label{cell-like-maps}
    
    If $M$ is a manifold. A cell-like map $f: M \to X$ is a continuous proper (preimage of compact is compact) surjective map and for every $x \in X$ and $U$ open neighbourhood of $f^{-1}(x)$ there exists a neighbourhood $V \subset U $ of $f^{-1}(x)$ such that $V$ contracts in $U$. 
\end{definition}

If $M^n$ is manifold and $M\rightarrow X$ is a cell-like map, then $X$ is a homology manifold; see for example \cite{decompositionsofmanifoldsdaverman}. Cell-like maps appear naturally. For example, if $f_i\colon M\rightarrow X$ is a sequence of homeomorphisms that converge uniformly to a map $f$, $f$ in general will not be a homeomorphism, but it will be a cell-like map. In fact, a cell-like map between $n$-manifolds is a limit of homeomorphisms; this is a deep theorem due to Siebenmann \cite{approximatingcellularmapsbyhomeossiebenmann}. This result is known as Siebenmann's approximation theorem. Quinn showed that it extends to dimension 4 in \cite{EndsofmapsIII}.

If $X$ is a homology $n$-manifold, then when is it a cell-like image of an $n$-manifold? Not always; see \cite{BryantFerryMioWeinberger}. Quinn observed that there is an obstruction to this phenomenon \cite{obstructiontoresolutionofhomologymanifolds}.

\begin{thm}
\label{quinn's theorem}
    
    If $X^n$ is a connected ANR homology manifold. Then there exists an $\mathrm{I}(X)\in 8 \mathbb{Z}+1$ such that 

    \begin{enumerate}
        \item If $U$ is open in $X$, $\mathrm{I}(U)=\mathrm{I}(X)$.
        \item $\mathrm{I}(X\times Y)= \mathrm{I}(X)\times \mathrm{I}(Y)$.
        \item If $n\geq 4$, $\mathrm{I}(X)=1$ if and only if $X$ is a cell-like image of an $n$-manifold.
    \end{enumerate}
 
\end{thm}

\begin{remark}
Note that in this paper we will only restrict our attention to homology manifolds without boundary.

\end{remark}

If $X$ is a cell-like image of an $n$-manifold $M$, then a cell-like map $f\colon M\rightarrow X$ will be termed a \textit{resolution} and $X$ will be said to be \textit{resolvable.}

\subsection{Gromov--Hausdorff Convergence}

In this section, we recall the notion of Gromov--Hausdorff convergence. For a good reference on this topic, we refer the reader to \cite{burago2022course}.

\begin{definition}
Let $(X,d_{X}),(Y,d_{Y})$ be compact metric spaces. Fix $\epsilon>0$. A map $f\colon (X,d_{X})\rightarrow (Y,d_{Y})$ is an $\epsilon$-isometry if

\begin{enumerate}
    \item $f$ is $\epsilon$-surjective: For every $y\in Y$ there exists an $x\in X$ such that $d_{Y}(f(x),y)\leq \epsilon$.
    \item $f$ is $\epsilon$-distance preserving: For $x_1,x_2\in X$, $|d_{Y}(f(x_1),f(x_2))-d_{X}(x_1,x_2)|\leq \epsilon.$ 
\end{enumerate}
\end{definition}
Armed with the definition of an almost isometry, we can now recall Gromov--Hausdorff convergence.
\begin{definition}
    Let $\{X_i\}_{i=1}^{\infty}$ be a sequence of compacta, and suppose $X$ is a compactum. Then we say $X_i\rightarrow_{GH}X$ if there exists a sequence $\epsilon_i\rightarrow 0$ and $\epsilon_i$-isometries $f_i\colon X_i\rightarrow X$.
\end{definition}
Note Gromov--Hausdorff convergence induces a metric $d_{GH}$ on the isometry classes of compacta.

\subsection{Controlled topology}

\begin{definition}
\label{contractibility-function}
A function $\rho\colon [0,R]\rightarrow [0,\infty)$ is a contractibility function if $\rho(t)\geq t$ for all $t$, $\rho(0)=0$ and $\rho$ is continuous at $0$. If $X$ is  a metric space, then $\rho$ is a contractibility function for $X$ if for each $t\leq R$, $B_t(x)$ contracts in $B_{\rho(t)}(x)$.

\end{definition}
We now recall the $\mathrm{LGC}(n,\rho)$ and $LC^n$ conditions.

\begin{definition}\label{LGC-Condition}
Let $\rho\colon [0,R]\rightarrow [0,\infty)$ be a contractibility function. We say that $(X,d)\in \mathrm{LGC}(n,\rho)$ if each map $\alpha \colon \mathbb{S}^k\rightarrow (X,d)$ $k\leq n$,  with $\mathrm{diam}(\alpha)<R$, extends to a map $\hat{\alpha}\colon D^{k+1}\rightarrow (X,d)$ with $\mathrm{diam}(\hat{\alpha})\leq \rho(\mathrm{diam}(\alpha))$.
\end{definition}

\begin{definition}
A metrizable space $X$ is $LC^n$ if for every $x\in X$, every neighbourhood $U$ of $x$ there exists a neighbourhood $V$ of $x$ in $U$ such that every map $\alpha \colon \mathbb{S}^k\rightarrow V$; $k\leq n$, is null-homotopic in $U$.
\end{definition}

\begin{definition}
Let $X$ be a metric space and let $\delta>0$. A map $e\colon W\rightarrow X$ is \textit{$(\delta,1)$-connected} if, given a relative $2$-complex $(R,S)$, where $i\colon S \hookrightarrow R$ is the inclusion, and a commutative diagram

\[
\begin{tikzcd}
S \arrow[r, "s"] \arrow[d, "i"] & W \arrow[d, "e"] \\
R \arrow[r, "r"']               & X               
\end{tikzcd},
\]
there exists a map $E\colon R\rightarrow W$ such that $E\circ i=s$ and $d(e\circ E,r)<\delta$.

\end{definition}

For example, homeomorphisms are trivially $(\delta,1)$-connected for every $\delta>0$.

Next, we recall the $\delta$-lifting property from \cite{DFW}.
\begin{definition}
A map $e\colon W\rightarrow X$ has the $\delta$-lifting property in dimensions $\leq k$ if for every PL pair $(P,Q)$, $\mathrm{dim}(P)\leq k$, given any commutative diagram

\[
\begin{tikzcd}
Q \arrow[r, "s"] \arrow[d, "i"] & W \arrow[d, "e"] \\
P \arrow[r, "r"']               & X               
\end{tikzcd},
\]

there exists a map $E\colon P\rightarrow W$ such that $E\circ i=s$ and $d(e\circ E,r)<\delta$.

\end{definition}

In particular, if a map $e\colon W\rightarrow X$ has the $\delta$-lifting property in dimensions $\leq 2$, then $e$ is $(\delta,1)$-connected. In \cite[Proposition 6.7]{DFW}, the following result was shown.

\begin{prop}
\label{delta-lifting-property.}
If $X$ is a compactum such that $X$ is a $GH$-limit of closed $n$-manifolds with a uniform contractibility function $\rho$. Then for every $\epsilon>0$ there exists a $\delta>0$ such that for every closed metric $n$-manifold $M$ with contractibility function $\rho$, with $d_{GH}(M,X)<\delta$, there exists a $\epsilon$-isometry $f\colon M\rightarrow X$  with the $\epsilon$-lifting property in dimensions $\leq n+1$.

\end{prop}

\begin{definition}
If $e\colon M\rightarrow X$ is a proper map to a metric space $X$, then $(M,\partial_0M,\partial_1M)$ is a $(\delta,h)$-cobordism if the tracks of the deformations witnessing the cobordism have diameter $<\delta$ in $X$.
\end{definition}

We now recall two deep theorems from controlled topology. The first is the thin $h$-cobordism theorem, and the second is the $\alpha$-approximation theorem.

\begin{thm}
[Thin $h$-cobordism theorem; Quinn \cite{QuinnEndsofMaps,EndsofmapsIII}] Suppose $X$ is a compact metric space that is in $LC^1$. Given $\epsilon>0$, there exists a $\delta>0$ such that if $e\colon W\rightarrow X$ is  $(\delta,1)$-connected and is a proper $(\delta,h)$-cobordism of dimension $n+1\geq 5$, then $W$ has an $\epsilon$-product structure over $X$.

\end{thm}

The next theorem is the $\alpha$-approximation theorem due to Chapman and Ferry \cite{ChapmanFerry,Ferry}

\begin{thm}
[$\alpha$-approximation theorem; Chapman and Ferry, \cite{ChapmanFerry}] \label{alphaapproximationtheorem}
Let $(N^n,d)$ be a closed metric $n$-manifold with $n\geq 5$. Then, for every $\epsilon>0$, there exists a $\delta>0$ such that if $f\colon M^n\rightarrow N^n$ is a $\delta$-equivalence, then $f$ is $\epsilon$-close to a homeomorphism $h\colon M^n\rightarrow N^n$.
\end{thm}

Note that the $\alpha$ approximation theorem is also true in dimension 4; see \cite[p. 407]{ferryweinberger} and \cite{approximatinghomotopyequivalencesbyhomeosdim4}.

A map $f\colon X\rightarrow Y$ between metric spaces is a $\delta$-map if the diameters of each fiber is $\leq \delta$. Utilizing the $\alpha-$approximation theorem, one can obtain the following; see \cite[p. 407]{ferryweinberger} (note once again that the $\alpha$-approximation theorem is true in dimension 4).

\begin{thm}
Let $(M^n,d)$ be a closed metric $n$-manifold with $n\geq 4$. Then, for every $\epsilon>0$, there exists a $\delta>0$ such that if $g\colon M^n\rightarrow N^n$ is a $\delta$-map, then there exists a homeomorphism $h\colon N\rightarrow M$ such that $h\circ g$ is $\epsilon$-homotopic to the identity.
\end{thm}

Finally, we need the following result, whose ANR analogue is easy to prove and well known. First, we recall the following definition.

\begin{definition}
    Let $f_1,f_2 \colon Z \longrightarrow X $ be two  maps. We say that $f_1$ and $f_2$ are $\epsilon$-homotopic if there is a homotopy $H\colon Z \times I \longrightarrow X$ from $f_1$ to $f_2$ such that $\diam(H(\{z\} \times I)) < \epsilon$ for each $z \in Z$. In which case, $H$ is called an $\epsilon$-homotopy.
\end{definition}
\begin{prop}
\label{close-are-epsilon-homotopic}
Let $X$ be a compact metric space that is in $LC^n$. For every $\epsilon>0$ there exists a $\delta(\epsilon,X)>0$ such that any two continuous maps $f,g\colon Z\rightarrow X$ defined on a metric space $(Z,d)$ with $\mathrm{dim}(Z)\leq n$ that are $\delta$-close are $\epsilon$-homotopic.
\end{prop}
For a proof, see \cite[Proposition 2.2]{valov}. Note that  when $X$ is an ANR, the result is well known, and is easy to see; however we are interested in non-ANR limits.

Note, if $X\in \mathrm{LGC}(n,\rho)$ then $X$ is in $LC^1$.

To construct the contractibility function in Theorem \ref{cell-like-images-of-spheres}, we require some preparations. First, we require the following lemma; see \cite{Borsuk} and \cite[Proposition 2.1]{Moore}.

\begin{lemma}
\label{borsuks}

If $X$ is a compact $n$-dimensional metric space. Then $X$ is an Absolute Neighborhood Retract (ANR) if and only if $X\in \mathrm{LGC}(n,\rho)$ for some contractibility function $\rho$.

\end{lemma}

It is well known that every compact $n$-dimensional manifold is an $\mathrm{ANR}$.

\begin{remark}
If $X$ is a compact metric space in $\mathrm{LGC}(n,\rho)$, it need not have finite covering dimension, as the examples due to Dranishnikov demonstrate.
\end{remark}

Next, we recall the following lemma \cite[Example 4]{petersen-GH-Convergence-book}.

\begin{lemma}
Let $\rho \colon [0,R]\rightarrow [0,\infty)$ be a contractibility function. Suppose $(X,d_{X})$ is a compact metric space, $\mathrm{dim}(X)\leq n$. If $(X,d_{X})\in \mathrm{LGC}(n,\rho)$ then there exists a contractibility function $\overline{\rho}\colon [0,\overline{r}]\rightarrow [0,\infty]$ that depends only on $\rho$ and $n$, such that $\overline{\rho}$ is a contractibility function for $(X,d_{X})$,

\end{lemma}

\begin{corollary}
\label{LGC-Finite-Dim-Imply-Common-Contractibility-Function}

Let $\rho$ be a contractibility function. If $\{M_i^n\}_{i=1}^{\infty}$ is a sequence of closed metric $n$-manifolds so that all $M_i^n$ are in $\mathrm{LGC}(n,\rho)$ then all the $\{M_i\}_{i=1}^{\infty}$ have a common contractibility function.
\end{corollary}

\subsection{Elements from Dimension Theory}

In the proof of Theorem \ref{moore'sconjecture}, we will show how to construct a controlled $h$-cobordism. One of the  difficulties is that the deformations witnessing an $h$-cobordism need not be small over an arbitrary control space. To address this issue we will use the theory of multi-valued maps. The content of this section is taken from \cite{brodskyetalI}.

First, we recall the definition of a multivalued map.
\begin{definition}
Let $X,Y$ be non-empty sets. A multivalued map between $X$ and $Y$, denoted $F\colon X\rightarrow Y$, is a map such that for each $x\in X$, $F(x)$ is a non-empty subset of $Y$.
\end{definition}

Much like single-valued functions, multi-valued functions have a notion of a graph. The graph of  a multivalued-map $F$ is denoted by
\[
\Gamma_{F}= \{(x,y): x\in X \text{, and } y\in F(x)\}
\]

\begin{definition}
Let $L$ be a CW complex. We say that $\mathrm{e}-dim(X)\leq [L]$ if for any map $f\colon A\subseteq X\rightarrow L$, where $A$ is closed in $X$, extends to a map $\hat{f}\colon X\rightarrow L$.
\end{definition}
In other words, $L$ is an \textit{absolute extensor} for $X$.
Recall that $\mathrm{dim}(X)\leq n$ if and only if $e-\mathrm{dim}(X)\leq [\mathbb{S}^n]$. 
\begin{definition}
Let $L_1,L_2$ be $CW$ complexes. We write $[L_1]\leq [L_2]$ if whenever $X$ is a space such that $e-\mathrm{dim}(X)\leq [L_1]$ then $e-\mathrm{dim}(X)\leq [L_2]$.
\end{definition}

\begin{definition}
A sequence of multi-valued map $(F_k\colon X\rightarrow Y)_{k=0}^n$ define a filtration for a multi-valued mapping $F\colon X\rightarrow Y$ if for each $x\in X$,  $F_0(x)\subseteq...\subseteq F_n(x)\subseteq F(x)$.
\end{definition}

\begin{definition}
Let $L$ be a CW complex. A pair of spaces $V\subseteq U$ is said to be $[L]$-connected if for every paracompact space $X$ with $\mathrm{e}-dim(X)\leq [L]$, any mapping from a closed subset $A\subseteq X\rightarrow V$ extends to a map $X\rightarrow U$.
\end{definition}

A filtration $(F_k)_{k=0}^n$ of a multi-valued function $F: X \rightarrow Y $ is \emph{fiberwise $[L]$- connected} if $F_i(x) \subseteq F_{i+1}(x)$ is $[L]$-connected for any $x \in X$ and any $i < n$.


\begin{definition}
     Let $X,Y$ be topological spaces. A multivalued map $G\colon X\rightarrow Y$ is complete if  there exists a $G_{\delta}$ subset $S\subseteq X\times Y$ such that $\{x\}\times G(x)\subseteq S$ for each $x$, and $\{x\}\times G(x)$ is closed in $S$.
\end{definition}

A filtration of $F$ is said to be complete if each $F_i$ is complete. 


\begin{definition}
    A multivalued map $F\colon X\rightarrow Y$ is said to be $[L]$-continuous at $(x,y)\in \Gamma_{F}$ if for any neighbourhood $Oy$ of $y$, there exists a smaller neighbourhood $O'y$ of $y$ and a neighbourhood $Ox$  of $x$ such that for all $x'\in Ox$, $F(x')\cap O'y\subseteq F(x')\cap Oy$ is $[L]$-connected.
\end{definition}

A multivalued map $F$ is said to be $[L]$-continuous if it is $[L]$-continuous at each $(x,y) \in \Gamma_F$. A filtration $(F_i)_{i=1}^n$ is said to be $[L]$-continuous  if each $F_i$ is $[L]$-continuous. 

Multivalued maps that are $[L]$-continuous are also termed lower $[L]$-continuous maps; see \cite{survey-on-multivalued-mappings} for a survey on closely related topics. 

We will prove the next simple lemma which  will allow us  to check the lower $[L]$-continuous property of a filtration, using that each  $\Gamma_{F_i}$ is open.
\begin{lemma}
\label{continuity-of-multi-valued-maps}
Let $M^m,N^n$ be compact manifolds  of dimensions $m,n$, respectively, with or without boundary. Assume $F\colon M^m\rightarrow N^n$ is a multivalued map. Assume $\Gamma_{F}$ is an open subset of $M\times N$.  Then, $F$ is $[\mathbb{S}^m]$-continuous.

\end{lemma}

\begin{proof}
Let $(x,y)\in \Gamma_{F}$. Hence $y\in F(x)\subseteq N^n$. Let $Oy$ be any neighborhood of $y$ in $N$. Consider $(M\times Oy)\cap \Gamma_{F}$. Since $\Gamma_{F}$ is open in $M\times N$ and $(x,y)\in (M\times Oy)\cap \Gamma_{F}$, it follows from the tube lemma that there exist  open subsets $O_{x}\owns x$ in $M$ and $N_y\owns y$ in $N_y$ such that $(x,y)\in O_x\times N_y\subseteq  (M\times Oy)\cap \Gamma_{F}$. Since $N$ is locally contractible, there exists a sufficiently small neighborhood $O'y$ of $y$ in $N_y$, such that $O'y$ contracts in $N_y$. For $x'\in Ox$,

\[F(x')\cap Oy'= O'y\subseteq N_{y}\subseteq F(x')\cap O_y.\]

Since $N$ is an ANR, the result follows.
\end{proof}

Finally, we state the following theorem, which will enable us to construct the desired controlled $h$-cobordism.
\begin{thm}
\label{stratifyingmapswithcontrol}
Let $L$ be a CW complex, and assume that $[L]\leq [\mathbb{S}^n]$ is for some $n$. Let $X$ be a paracompact space with $e-dim(X)\leq [L]$ and let $Y$ be a complete metric space. Suppose a multivalued mapping $F\colon X\rightarrow Y$ admits a lower $[L]$-continuous, complete, and fiberwise $[L]$-connected $n$-filtration $F_0\subseteq F_1\subseteq...\subseteq F_n\subseteq F$. If $f\colon A\rightarrow Y$ is a continuous mapping, $A\subseteq X$ is closed and $f(a)\in F_0(a)$ for each $a\in A$. Then there exists a continuous (singlevalued!) map $\tilde{f}\colon X\rightarrow Y$ such that $\tilde{f}$ extends $f$ and $\tilde{f}(x)\in F(x)$ for each $x$.
\end{thm}

\section{Proof of Results}

\subsection{Proof of theorem \ref{moore'sconjecture}}

Before embarking on the proof, we make a few comments. Consider an $h$-cobordism $(W,\partial_0W,\partial_1W)$. A deformation retraction $R\colon W\times [0,1]\rightarrow W$ to a boundary component, say $\partial_0W$, need not be ``small''. However, it is small near $\partial_0W$. Indeed, by definition of an $h$-cobordism, $R$ satisfies: 
\[
R(w,0)=w \quad  \text{ for all  }w\in W,
\]
\[
R(w,t)=w \quad\text{ for all  }t\in [0,1] \text{ and  } w\in \partial_0W,
\]
and 
\[
R(w,1)\in \partial_0W  \quad \text{for all $w\in W.$}
\]
In our case, $W$ will be a certain product, making the latter condition not hard to arrange.

Thus, in our setting, the motivation was whether (by possibly different deformations) one can construct a controlled cobordism between $\partial_0W$ and $\partial_1W$ that is small once projected to the limiting space $X$ (for then, the proof in \cite{alattar-tadmanI} could be used); familiarity with the proof of the Grove-Petersen-Wu stability theorem \cite{GPW,Grove-Petersen-Wu-erratum} or Quinn's uniqueness of resolutions \cite{QuinnEndsofMaps} suggested that such a construction should be possible. Theorem \ref{stratifyingmapswithcontrol} provides such a method in our setting. Indeed, by analogy to stratified space theory, we require smallness conditions on a ``lower skeleton'' to extend  to smallness conditions to a higher skeleton. Consider $W\times \{0\} \cup \partial_0W\times [0,1]$. The idea is to ensure that this union is sent to a  lower skeleton that is defined by smallness conditions, and then apply Theorem \ref{stratifyingmapswithcontrol} to extend this map, in a controlled fashion, to a global map defined on $W \times [0,1]$.  This should be compared with the homotopy extension property (see for example \cite{Hatcher}); indeed in our setting, our argument serves as a variation of the homotopy extension property, and it was  conceived with the homotopy extension property in mind.

\begin{proof}[Proof of Moore's Conjecture]

By Corollary \ref{LGC-Finite-Dim-Imply-Common-Contractibility-Function}, each $\omega(t)$, $t<1$ has a common  contractibility function, say $\rho$ and $X=\omega(1)$ is in $\mathrm{LGC}(n,\rho)$.

Now, let $\epsilon>0$. By Quinn's thin $h$-cobordism theorem, there exists a $\delta>0$ such that any proper $(\delta,h)$-cobordism over $X$ that is $(\delta,1)$-connected, is an $\epsilon$-product over $X$.

Now fix $\epsilon'>0$. For $\epsilon'>0$ sufficiently small, we choose numbers $c_0,c_1,\cdots c_{n+2}$ such that

    \begin{enumerate}
        \item $3\epsilon'<c_0$.
        \item $\rho(c_i + 6\epsilon') + 6\epsilon'<c_{i+1}$ for $i=0,1,2,\dots, n+1$.
        \item $c_{n+2}<\delta/2$.
    \end{enumerate}

This is possible because $\rho(\epsilon')\rightarrow 0$ as $\epsilon'\rightarrow 0$.

By  Proposition \ref{close-are-epsilon-homotopic}, there exists a $\delta_1(\epsilon',X)>0$ such that two maps $Z\rightarrow X$, which are $\delta_1$-close for a space $Z$ with $\mathrm{dim}(Z)\leq n$, are $\frac{\epsilon'}{4}$-homotopic.

By \cite{petersen-GH-Convergence-book}, there exists a $\delta_2>0$ such that if $t\in [\delta_2,1)$, then there exists a continuous $\frac{\epsilon'}{4}$-isometry $f_t\colon \omega(t)\rightarrow X$. 

Now, for $1>s>t$,  there exists a partition $t=t_0<t_1<t_2<t_3<...<t_\ell=s$ of $[t,s]$ such that for each $i$, there exists a homeomorphism $h_{t_{i+1},t_i}\colon \omega(t_{i+1})\rightarrow \omega(t_i)$ that is an $\frac{\epsilon'}{4}$-isometry; compare \cite[p. 43-44]{Mooresthesis}.

Put $h_{st}$ to be the composition
\[h_{t_1,t_0}\circ h_{t_2,t_1}\circ...\circ h_{s, t_{l - 1}}.\]
Notice that for each $i$, $f_{t_{i}}\circ h_{t_{i+1},t_{i}}$ is an $\frac{3\epsilon'}{4}$ isometry. 

Next, notice that $d(f_{t_{i}}\circ h_{t_{i+1},t_{i}},f_{t_{i+1}})$ need not be small.  Thus we need to make the following adjustments. For $t$ sufficiently close to 1, and $1>s>t$, we may refine the partition as constructed above, so that the errors of $f_{t_i}$ and $h_{t_{i+1},t_i}$ are as small as we please and further, by standard properties of Gromov--Hausdorff convergence,  for each $i$, there exists an isometry $I_{t_{i+1},t_i}\colon X\rightarrow X$ such that $I_{t_{i+1},t_i}\circ f_{t_i}\circ h_{t_{i+1},t_i}$ and $f_{t_{i+1}}$  are $\delta_1$-close. Hence, by the result mentioned above, there exists an $\frac{\epsilon'}{4}$ homotopy between them.

Now, let $H_{t_{i+1},t_i}\colon \omega(t_{i+1})\times [0,1]\rightarrow  X$ be the $\frac{\epsilon'}{4}$ homotopy between $I_{t_{i+1}, t_i} \circ f_{t_i}\circ h_{t_{i+1},t_i}$ and $f_{t_{i+1}}$. Put $W$ to be the mapping cylinder of $h_{st}\colon \omega(s)\rightarrow \omega(t)$ \footnote{Recall, $W= \frac{\omega(t)\times[t,s]\coprod \omega(s)}{(x,s)\sim h_{st}^{-1}(x)}$}. Thus, $W$ is naturally a product $\omega(t)\times [t,s]$. In what follows we identify $W$ with this product through the canonical homeomorphism  $\zeta \colon W\rightarrow \omega(t)\times [t,s]$. To simplify notation, in what follows, we denote

\[I_{t_{i+j},t_i}=I_{t_{i+j},t_{i+j-1}}\circ\cdots \circ I_{t_{i+2},t_{i+1}}\circ I_{t_{i+1},t_i}.\]
 \[h_{t_{i+j},t_i}=h_{t_{i+1},t_i}\circ h_{t_{i+2},t_{i+1}}\circ ...\circ h_{t_{i+j},t_{i+j-1}}.\]
 \[h_{t_i,t_i}=id.\]
\[I_{t_i,t_i}=id.\]

For $t$ very close to $1$, by considering the homotopies constructed above, it is not hard to see that for $1>s>t$, there exists a continuous map $e\colon \omega(t) \times [t,s]\rightarrow X$  with the following properties:

\begin{enumerate}
    \item If $r\in [t_i,t_{i+1}]$, then $d_{X}(e(x,r),e(x,t_{i+1}))<\epsilon'$.
    \item $e(x,t_0)=f_{t_0}(x)$.
    \item $e(x,t_i)=I_{t_i,t_0}^{-1}f_{t_i}h_{t_i,t_0}^{-1}(x)$ 

\end{enumerate}
 
 We will now verify that $e$ is a proper $(\delta,h)$ cobordism that is $(\delta,1)$-connected. The proof of $(\delta,1)$- connectedness will be similar. Thus we prove in detail the $(\delta,h)$ cobordism part. The plan is to construct deformation retract $R\colon W\times [0,1]\rightarrow W$ to a boundary component that is small once projected to $X$ (the retraction to the other boundary component will be similar).
 
As a preliminary, fix $r\in [t_i,t_{i+1}]$. Endow $\omega(t)$ with the metric $d_i$ given by 
\[d_i(x,y)=d_{\omega(t_{i+1})}(h_{t_{i+1},t}^{-1}(x),h_{t_{i+1},t}^{-1}(y)).\]

Properties $(1)+(3)$ imply that if we set $\varphi_r(x)=e(x,r)$. Then,  $\varphi_r\colon (\omega(t),d_i)\rightarrow X$ is an $3\epsilon'-$isometry.

     Put $M= \omega(t)$. Now we will construct a filtration of multivalued functions $R_0, R_1, \dots R_{n+2}: W \times [0,1] \longrightarrow M$. 
For $(x,r)\in W$, $u\in [0,1]$, put   
    \[
     R_i(x, r, u) = \{m\in M : d_X(e(m, (1-u)r+ut), e(x, r)) < c_i\}, \]

Note that $R_i(x,r,u)$ is an open subset of $M$. We now verify that $R_0, \dots, R_{n+2}$ satisfy the hypothesis of the theorem \ref{stratifyingmapswithcontrol}. Observe that $e-\dim(W \times [0,1] \le [\mathbb S^{n+2}]$.  We begin by establishing that  $R_0(x,r,u)$ is not empty. To that end, choose $i$ such that $(1-u)r+ut\in [t_i,t_{i+1}]$. Since the map $\varphi_{(1-u)r+ut}\colon (M,d_i)\rightarrow X$ is a $3\epsilon'$ isometry, there exists a $m\in M$ such that 
\[d_{X}(\varphi_{(1-u)r+ut}(m),e(x,r))<3\epsilon'<c_0.\]

Since $\varphi_{(1-u)r+ut}(m)=e(m,(1-u)r+ut)$, we immediately get that $R_0(x,r,u)\neq \varnothing$.

    Fix $i$ and fix $(x,r,u) \in W \times [0,1]$,  we will show that $R_i(x,r,u) \subseteq R_{i+1}(x,r,u)$ is $[\mathbb S ^{n+2}]$-connected. Since every manifold is an ANR, it suffices to show that $R_i(x,r,u)$ is contractible in $R_{i+1}(x,r,u)$.  To that end, observe that there exists a $k$ such that  $(1-u)r+ut \in [t_k,t_{k+1}]$. As shown above, $\varphi_{(1-u)r+ut}$ is an $3\epsilon'$-isometry with respect to the metric $d_{k}$ induced from $\omega(t_{k+1})$. 
    
This means that for any $(x,r,u)\in W \times [0,1] $ there exists an $m \in M$ such that $d_X(e(m, (1-u)r + ut), e(x,r)) \le 3\epsilon'$. Fixing any $p \in R_i(x,r,u)$, we have that
    \begin{align*}
        d_{k}(m,p) &\leq d_X(e(p, (1-u)r + ut), e(m, (1-u)r + ut) + 3\epsilon' \\
        &\leq d_X(e(p, (1-u)r + ut), e(x,r)) + d_X(e(x,r), e (m, (1-u)r +ut)) + 3\epsilon ' \\
        &< c_i + 3 \epsilon' + 3\epsilon' = c_i + 6\epsilon'.
    \end{align*}
     The last inequality holds since $p\in R_i(x,r,u)$. Now, we know that we have a common contractibility function $\rho$. Thus if we choose $r_i = c_i + 6\epsilon'$, we have the following inclusions
     \[
     R_i(x,r,u) \subseteq B_{r_i}^{d_{k}}(m) \subseteq B^{d_{k}}_{\rho(r_i)}(m) \subseteq R_{i+1}(x,r,u),
     \]
     In more detail, we have the first inclusion by the choice of $r$ and the second one by the contractibility function. We  will now verify the  third inclusion:  We will that use that $c_{i+1} > \rho(c_i + 6\epsilon') + 6 \epsilon'$. Indeed, for any $p \in B^{d_{k}}_{\rho(r_i)}(m)$:
     \begin{align*}
         d_X(e(p, (1-u)r +ut), e(x,r)) &\leq d_X(e(p, (1-u)r + ut), e(m,(1-u)r + ut)) \\
         &+ d_X(e(m, (1-u)r+ ut) , e(x,r))\\
         &\leq d_{k}(m,p) + 3\epsilon' + 3\epsilon'\\
         &< \rho(c_i + 6\epsilon') + 6\epsilon' < c_{i+1}
     \end{align*}
     
     Indeed, recall that $r_i= c_i+6\epsilon'$. Hence $R_i(x,r,u)$ is contractible in $R_{i+1}(x,r,u)$.

     Now, we will prove that the filtration is complete. Since $e $ is continuous,then we consider the graph of $R_i$:
    \[
    \Gamma_i = \{(x,r,u,p) \in W \times [0,1] \times M : d_X( e(p, (1-u)r+ut), e(x,r)) < c_i \}.
    \]
     $\Gamma_i$ will be the required $G_{\delta}$ set (it is clear that $\Gamma_i$ is $G_{\delta}$). Moreover, $\{(x,r,u)\} \times R_i(x,r,u) = \Gamma_i \cap (\{(x,r,u)\} \times M ) $. Since $\{(x,r,u)\} $ is closed in $W \times [0,1]$, it follows $\{(x,r,u)\} \times R_i(x,r,u)$ will be closed  in  $\Gamma_i$ equipped with subspace topology.

    It only remains to check the lower $[\mathbb S^{n+2}]$-continuous property; this however follows from Lemma \ref{continuity-of-multi-valued-maps}. Namely, the graph of each $R_i$ is open.

    Let $A = (W \times 0 ) \cup (M \times {t} \times [0,1])$ and let $f: A \longrightarrow M$ defined by projecting to the first factor.

    It is obvious that $f(x,r,u)\in R_0(x,r,u)$. Thus appealing to theorem \ref{stratifyingmapswithcontrol}, we get a map $H\colon W\times I\rightarrow M$ that extends $ f$, and further, $H(x,r,u)\in  R_{n+2}(x,r,u)$. Now set $R\colon W\times I\rightarrow W$ by $R(x,r,u)= (H(x,r,u),(1-u)r+ut)$. This map $R$ satisfies the desired properties. Thus, $e$ is a $(\delta, h)$-cobordism.

  We will now show how to invoke \cite[Second proof]{alattar-tadmanI}, to get the desired result; 
  compare \cite[p. 444]{BryantFerryMioWeinberger}.  To that end, combining all the above, we see that for every $\epsilon>0$, for $t$ close to $1$, and $s>t$, $s<1$, there exists a homeomorphism $h\colon \omega(t)\rightarrow \omega(s)$ that is small once projected to $X$. In particular, we have an $\epsilon$-commutative diagram:

  \begin{center}
\begin{tikzcd}
\omega(t) \arrow[rr, "h"] \arrow[rd, "f_t"'] &   & \omega(s) \arrow[ld, "I_{st}^{-1}\circ f_s"] \\
                                                        & X &                               
\end{tikzcd}

\end{center}

Choose $t_i>t$ so that $t_i\rightarrow 1$, $t_{i+1}>t_i$, and $t_i<1$. Consider $\omega(t_i)$. Since $\omega$ is continuous, $\omega(t_i)\rightarrow_{GH}\omega(1)=X$.  Consider the following diagram.

\begin{center}
\begin{tikzcd}[column sep=22pt]
\omega(t_i) \arrow[ddd, "f_{t_i}"'] \arrow[rrrr, "h_{i}"] &  &  &  & \omega(t_{i+1}) \arrow[llllddd, "{I_{t_{i+1},t_i}^{-1}\circ f_{t_{i+1}}}"'] \arrow[rrrr, "h_{i+1}"] &  &  &  & \omega(t_{i+2}) \arrow[llllllllddd, "{I_{t_{i+1},t_i}^{-1}\circ I_{t_{i+2},t_{i+1}}^{-1}\circ f_{t_{i+2}}}" description] \arrow[rrrr, "h_{i+2}"] &  &  &  & \omega(t_{i+3}) \arrow[llllllllllllddd, "{I_{t_{i+1},t_i}^{-1}\circ I_{t_{i+2},t_{i+1}}^{-1}\circ I_{t_{i+3},t_{i+2}}^{-1}\circ f_{t_{i+3}}}"] \arrow[r] & ... \\
                                                          &  &  &  &                                                                                                     &  &  &  &                                                                                                                                                  &  &  &  &                                                                                                                                                           &     \\
                                                          &  &  &  &                                                                                                     &  &  &  &                                                                                                                                                  &  &  &  &                                                                                                                                                           &     \\
X                                                         &  &  &  &                                                                                                     &  &  &  &                                                                                                                                                  &  &  &  &                                                                                                                                                           &    
\end{tikzcd}
\end{center}

Put $X_i = \omega(t_i)$. Choose $\epsilon_i\rightarrow 0$ such that $\sum_i\epsilon_i<\infty$. Then there exists a sequence $\{\eta_i\}_{i=0}^\infty$ and homeomorphisms $h_i\colon X_{\eta_i}\rightarrow X_{\eta_{i+1}}$ such that $d(f_{\eta_{i+1}}\circ h_i, f_{\eta_i})<\epsilon_i$ (the almost isometries $f_{\eta_i}$ are \textbf{not} the original almost isometries from the start of the proof; they are from the large diagram above, they are defined recursively as indicated there and are postcompositions of the original approximations with isometries).

Thus, the sequence  $f_{\eta_i}\circ h_{i-1}\circ ....\circ h_0$ converges to a map $f\colon X_{\eta_0}\rightarrow X$. Clearly, $f$ is surjective. We will verify that $f$ is cell-like. To that end, for each $i$, define a metric $d_i$ on $X_{\eta_0}$ by $d_i(x,y)=d_{X_{\eta_i}}(h_{i-1}\circ \cdots \circ h_0(x),h_{i-1}\circ \cdots \circ h_0(y))$. Clearly, all the $(X_{\eta_0},d_i)$ admit a uniform contractibility function $\rho$. It is easy to see that for $\epsilon>0$, and $i$ large enough, for $x,y\in X_{\eta_0}$, $|d_{X}(f(x),f(y))-d_{i}(x,y)|<\epsilon$. Thus if $f^{-1}(x)\subseteq U$, where $U$ is open, then for large $i$, and small $r>0$, $f^{-1}(x)\subseteq B_{r}^{d_i}(p)\subseteq B_{\rho(r)}^{d_i}(p)\subseteq U$.  Since $\rho$ is a contractibility function, $B_r^{d_i}(p)$ contracts in $B^{d_i}_{\rho(r)}(p)$. Hence, the inclusion $f^{-1}(x)\hookrightarrow U$ is null-homotopic. Since compact manifolds are ENR's, $f$ is cell-like \cite[p. 121]{decompositionsofmanifoldsdaverman}.

\end{proof}

\subsection{Proof of theorem \ref{thm:main.theorem}}
Before proceeding, we mention that proof of Theorem \ref{thm:main.theorem} will also prove Theorem \ref{cell-like-images-of-spheres}.

 We first recall the following result, which was shown in \cite{topping-man-chun}.

\begin{thm}
\label{topping-man-chun}

Let $\mathbb{S}^n$ be an $n$-sphere, where $n\geq 4$. Let $g_0$ be the standard metric on $\mathbb{S}^n$. Let $f\colon \mathbb{S}^n\rightarrow \mathbb{R}$ be a continuous function. Then there exists metrics $g_i$ on $\mathbb{S}^n$ with $\mathrm{scal}(g_i)>0$ such that $d_{g_i}$ converges uniformly to $d_{e^{2f}g_0}$. In particular, $(\mathbb{S}^n,d_{g_i})\rightarrow_{GH}(\mathbb{S}^n,d_{e^{2f}g_0})$.  Further, there exists a $C(f)<\infty$ such that $g_0/C \leq g_i \leq Cg_0$ for all $i$.
\end{thm}

Note that the theorem above was extended to dimension $3$ in \cite{kazaras2025codimension2drawstringsscalar}.

Now we state our main proposition, which we shall use repeatedly. 

\begin{prop}
\label{lemma:homeomorphism.induces.common.contractibility.function}
    Let $\{(M_i, d_{M_i})\}, \{(N_i, d_{N_i})\}$ be two sequences of  closed  metric $n$-manifolds. Assume we have a sequence of homeomorphisms $f_i\colon M_i\rightarrow N_i$ and $\epsilon_i\rightarrow 0$ so that 
    \[
    |d_{N_i}(f_i(m_i^1),f_i(m_i^2))-d_{M_i}(m_i^1,m_i^2)|\leq \epsilon_i
    \]
    for all $m_i^1,m_i^2\in M_i$. If $\{(N_i,d_{N_i})\}$ are all in $\mathrm{LGC}(n,\rho)$, then passing to a subsequence, $\{(M_i,d_{M_i})\}$ admits a common contractibility function.

\end{prop}

\begin{proof}
By passing to a subsequence, we may assume that $\epsilon_n$ is monotonically decreasing. Since $\rho$ is continuous at $0$, there exists an $r>0$ such that $\rho|_{[0,r]}$ is bounded. Hence, define $\tilde{\rho}\colon [0,r]\rightarrow [0,\infty)$ by $\tilde{\rho}(t)= \sup_{0\leq s \leq t}\rho(s)$. Then, each $(N_i,d_{N_i})$ is in $\mathrm{LGC}(n,\tilde{\rho})$. The advantage here is that $\tilde{\rho}$ is non-decreasing. We will now show that passing to a subsequence, $(M_i,d_{M_i})$ live in some $\mathrm{LGC}(n,\rho'')$. Once this is established, the result follows directly from Corollary \ref{LGC-Finite-Dim-Imply-Common-Contractibility-Function}. To that end, consider $\tilde{\rho}|_{[0,r/2]}$. Then choose $i$ large enough so that $\epsilon_i+\frac{r}{2}<r$. Let $\alpha \colon \mathbb{S}^k\rightarrow (M_i,d_{M_i})$ be so that $\mathrm{diam}_{M_i}(\alpha)<\frac{r}{2}$. Consider $f_i\circ \alpha \colon \mathbb{S}^k\rightarrow (N_i,d_{N_i})$. By hypothesis, $\mathrm{diam}_{N_i}(f_i\circ \alpha)\leq \mathrm{diam}_{M_i}(\alpha)+\epsilon_i<r$. Therefore, by the $\mathrm{LGC}$ property, there exists a continuous extension $\widehat{f_i\circ \alpha}\colon D^{k+1}\rightarrow (N_i,d_{N_i})$ so that $\mathrm{diam}{(\widehat{f_i\circ \alpha})}<\tilde{\rho}(\mathrm{diam}(f_i\circ \alpha))$. Now consider $f_i^{-1}\circ \widehat{f_i\circ \alpha}\colon D^{k+1}\rightarrow (M_i,d_{M_i})$. Note that this map extends $\alpha$. We compute its diameter:
\[
\diam_{M_i}(f_i^{-1} \circ \widehat{f_i\circ \alpha}) \leq \diam_{N_i}(\widehat{f_i\circ \alpha}) + \epsilon_i \leq \tilde{\rho}(\diam_{N_i}(f_i\circ \alpha )) + \epsilon_i \leq \tilde{\rho}(\diam_{M_i}(\alpha) + \epsilon_i) + \epsilon_i
\]

Notice that due to the dependency on $i$, we do not quite get a contractibility function. To get around this, we make the following claim.











\begin{claim*}[$\ast_{M_i}$]
    For every $\epsilon>0$ there exists a $\delta>0$ so that for $k\leq n$  and any $i$, if $\alpha \colon \mathbb{S}^k\rightarrow M_i$ satisfies diam$_{M_i}(\alpha)<\delta$, then there exists an extension $\overline{\alpha}\colon D^{k+1}\rightarrow M_i$ with $\mathrm{diam}(\overline{\alpha})_{M_i}<\epsilon$ 
\end{claim*} 

\begin{proof}[Proof of the claim.]

        Observe that by the $\mathrm{LGC}$ property, $(\ast_{N_i})$ holds; compare \cite[p.33-34]{Mooresthesis}.

        For $\epsilon>0$, there exists $\delta >0$ coming from $(\ast_{N_i})$. Let us consider $\delta/2$. Since $\epsilon_i \downarrow0$, there exists an $I$ such that if $i\geq I$ then  $\epsilon_i<\delta/2$  and $\epsilon_i<\frac{\epsilon}{2}$.

        Therefore, for any $\alpha \colon \mathbb{S}^k\rightarrow M_i$ with $\mathrm{diam}_{M_i}(\alpha)<\frac{\delta}{2}$, we can consider  $f_i\circ \alpha \colon \mathbb{S}^k\rightarrow N_i$ whose   diameter is less or equal than 
        $\diam_{M_i}(\alpha)+\epsilon_i$ $<\frac{\delta}{2}+\epsilon_i < \delta$.

       Then, there exists an extension $\widehat{f_i\circ \alpha}\colon D^{k+1}\rightarrow N_i$  with diameter at most $\epsilon/2$. Consider $\bar{\alpha}= f_i^{-1}\circ \widehat{f_i\circ \alpha} \colon D^{k+1}\rightarrow M_i$, this extension  of $\alpha$ will satisfy: 
       \[\diam_{M_i}(\widehat{\alpha})\leq \diam_{N_i}(\widehat{f_i\circ \alpha})+\epsilon_i < \epsilon.\]

       Now consider $i = 1,\cdots, I-1$. By Lemma \ref{borsuks}, each such $M_i$ admits a contractibility function $\rho_i\colon [0,R_i]\rightarrow [0,\infty)$ such that if $\alpha \colon \mathbb{S}^k\rightarrow M_i$ has diameter $<\delta<R_i$ then it extends to a map on $D^{k+1}$ with diameter $<\rho_i(\delta)$. By taking the maximum of the $\rho_i$ on the appropriate domain, we obtain a function $\overline{\rho}\colon [0,\overline{R}]\rightarrow [0,\infty)$  with a similar property. Choose a $\delta'$ so that  $\overline{\rho}(\delta')<\epsilon$.  Therefore choosing $\delta$ sufficiently small gives the desired result.

\end{proof}

By the above, we may choose a decreasing sequence $\delta_i\rightarrow 0$ with $\delta_i\leq \epsilon_i$ and the properties above holds. Thus we may define $\rho' \colon [0,\delta_1]\rightarrow [0,\infty)$ by letting $\rho'(t)= \epsilon_i$ for $\delta_{i+1}<t\leq \delta_i$ and $\rho'(0)=0$. This is a function satisfying the properties we seek.

\end{proof}

 Before proceeding we mention that if $\mathrm{Susp}(X)$ denotes the suspension over $X$, then $N$ denotes the north pole and $S$ denotes the south pole.

\begin{prop}
Let $X^n$ be a homology sphere with $\pi_1(X)\neq 0$, $n\geq 4$. Then there exists a cell-like map $f\colon \mathbb{S}^{n+1}\rightarrow \mathrm{Susp}(X)$ such that all fibers, except $f^{-1}(N)$ and $f^{-1}(S)$ are finite.
\end{prop}
\begin{proof}
Since $\mathrm{Susp}(X)$ contains manifold points, it follows from theorem \ref{quinn's theorem} that it must be a cell-like image of some manifold $M$. A cell-like map is a (fine) homotopy equivalence. Hence by the Poincaré conjecture $M$ is a sphere.  Now, by using Siebenmann's approximation theorem (see the introduction in \cite{bryant-lacher}), we may replace $f$ by a cell-like map   $f\colon \mathbb{S}^{n+1}\rightarrow \mathrm{Susp}(X)$  such that $f^{-1}(x)$ is a point if $x\notin \{N,S\}$. Assume without loss of generality that $f^{-1}(N)$ is finite. Then, $f^{-1}(N)$ must be a point. Hence, by Siebenmann's approximation theorem again, $\mathrm{Susp}(X)- \{S\}$ is a manifold. Therefore the only non-manifold point would be $S$. However, this is a contradiction. Thus, there exists a cell-like map $f\colon \mathbb{S}^{n+1}\rightarrow \mathrm{Susp}(X)$ such that all fibers, except $f^{-1}(N)$ and $f^{-1}(S)$ are finite.

\end{proof}

In what follows, $d_{GH}$ will denote the Gromov--Hausdorff distance on the isometry classes of compacta; see \cite{burago2022course}.

\begin{proof}[Proof of Theorem \ref{thm:main.theorem}]
By the previous proposition, there exists a cell-like map 
\[f\colon \mathbb{S}^{n+1}\rightarrow \mathrm{Susp(X)}.\]

Fix any geodesic distance $d$ on $\mathrm{Susp}(X)$. By the main theorem in \cite{ferryandborus} there exists Riemannian metrics $\tilde{g}_i$ on $\mathbb{S}^{n+1}$ so that $(\mathbb{S}^{n+1},d_{\tilde{g_i}})$ admits a uniform contractibility function $\rho$ so that 
\[(\mathbb{S}^{n+1},d_{\tilde{g_i}})\rightarrow_{GH} (\mathrm{Susp}(X),d).\]

Now let $\epsilon_i\rightarrow 0$ be a sequence of positive numbers so that $d_{GH}((\mathbb{S}^{n+1},d_{\tilde{g}_i}),(\mathrm{Susp}(X),d))\leq \epsilon_i$. 
Further, for each $i$, there exists a smooth function $\tilde{f}_i\colon  \mathbb{S}^{n+1}\rightarrow (0,\infty)$ such that

\[d_{GH}((\mathbb{S}^{n+1},d_{\tilde{g}_i}),(\mathbb{S}^{n+1},d_{\tilde{f}_i^2g_0}))\leq \frac{\epsilon_i}{2}.\] 
Furthermore, there exists $\delta_i\rightarrow 0$, and a  sequence of homeomorpshims that are $\delta_i$-isometries, see \cite{Liu}:
\[h_i\colon (\mathbb{S}^{n+1},d_{\tilde{f_i}^2g_0})\rightarrow (\mathbb{S}^{n+1},d_{\tilde{g}_i}).\]

Hence by Proposition \ref{lemma:homeomorphism.induces.common.contractibility.function}, passing to a subsequence, $\{(\mathbb{S}^{n+1},d_{\tilde{f}_i^2g_0})\}$ admits a common contractibility function, say $\tilde{\rho}$ (we have committed the mild sin of denoting a subsequence with the same indices as the original sequence).  Now define $f_i\colon \mathbb{S}^{n+1}\rightarrow \mathbb{R}$ by $f_i= \mathrm{log}\circ \tilde{f}_i$. Then, $\tilde{f}_i=e^{f_i}$. Therefore by theorem \ref{topping-man-chun}, for each $i$, there exists Riemannian metrics $\{g_k\}_{k}$ on $\mathbb{S}^{n+1}$ with $\mathrm{scal}(g_k)>0$ such that

\[(\mathbb{S}^{n+1},d_{g_k})\rightarrow_{GH} (\mathbb{S}^{n+1},{d_{\tilde{f}_i^2g_0}}).\]

More is true. For each fixed $i$, $d_{g_k}$ converge uniformly to $d_{\tilde{f}_i^2g_0}$.   Thus for each $i$, there exists an $k_i$ such that the identity map $\mathrm{id}\colon (\mathbb{S}^{n+1},d_{g_{k_i}})\rightarrow (\mathbb{S}^{n+1},d_{\tilde{f}_i^2g_0})$ is an $\tilde{\epsilon}_i$ isometry, where $\tilde{\epsilon}_i\rightarrow 0$. By Proposition \ref{lemma:homeomorphism.induces.common.contractibility.function}, passing to a subsequence $\{(\mathbb{S}^{n+1},d_{\tilde{f}_i^2g_0})\}$ admits a common contractibility function. Thus by Proposition \ref{lemma:homeomorphism.induces.common.contractibility.function}, passing to a subsequence again, $\{(\mathbb{S}^{n+1},d_{g_{k_i}})\}_i$ admits a common contractibility function.  Now by the triangle inequality, we get:

$$(\mathbb{S}^{n+1},d_{g_{k_i}})\rightarrow_{GH}(\mathrm{Susp}(X),d);$$

which is the conclusion we seek.

\end{proof}

\begin{remark}
    
We remark that Topping and Chun-Lee's result has been extended  dimension 3 in \cite{kazaras2025codimension2drawstringsscalar}.

 \end{remark}

\subsection{Additional Example}

We first state a simple lemma.

\begin{lemma}
Let $X$ be an ENR resolvable homology manifold with (covering) dimension $n\geq 6$. If $X\times \mathbb{R}\approx \mathbb{S}^n\times \mathbb{R}$  then $X$ is a cell-like image of  $\mathbb{S}^n$.
\end{lemma}

\begin{proof}
 By a result due to Quinn \cite[Corollary 3.2.2]{QuinnEndsofMaps}, $X\times \mathbb{R}^2$ is a manifold. Let $M$ be an manifold for which there exists a cell-like map $f\colon M\rightarrow X$. Then we have a cell-like map $M\times\mathbb{R}^2\rightarrow X\times \mathbb{R}^2$. Thus by Siebenmann's approximation theorem $M\times \mathbb{R}^2$ is homeomorphic to $X\times \mathbb{R}^2$. Hence $M\times \mathbb{R}^2$ is homeomorphic to $\mathbb{S}^n\times \mathbb{R}^2$. Thus, $M$ is a simply connected homology sphere. Hence by the Poincaré conjecture, $M$ is homeomorphic to $\mathbb{S}^n$.

\end{proof}
\begin{exmp}
We will show that there exists a compact ENR resolvable homology manifold $X$ for which $\mathrm{Homeo}(X)$ is not locally contractible, but nevertheless, for any geodesic metric $d$ on $X$, there exists Riemannian metrics $g_i$ on $\mathbb{S}^6$ with positive scalar curvature, uniform contractibility function $\rho$ and uniform lower positive volume bound $v>0$, and such that $(\mathbb{S}^6,g_i)\rightarrow_{GH}(X,d)$.

Indeed, consider $\mathbb{S}^6$ obtained via one point compactifying $\mathbb{R}^6$. Consider mutually disjoint non-cellular wild arcs $\alpha_1,\alpha_2,\cdots $ that are copies of the same arc $\alpha$ in unit balls translated by $(4n,0,0,0,0,0)$ $(n\geq 1)$. Let $X$ be the space so obtained by crushing each such arc to a point. It follows from \cite{andrew-curtis} that $X\times \mathbb{R}$ is homeomorphic to $\mathbb{S}^6 \times \mathbb{R}$ (cf. introduction in \cite{siebenmann1972deformation}). Thus by the previous lemma, $X$ is a cell-like image of $\mathbb{S}^6$ and so the result follows;  this example should be compared with \cite[Example 2.11]{alattar2024deformationslipschitzhomeomorphisms}.

\end{exmp}

\subsection{Equivariant Cell-Like Maps and Proof of theorem \ref{equivariant-moore}}

Proposition \ref{equivariant-resolutions}, although is interesting in its own right, serves as a justification for theorem \ref{equivariant-moore} by showing that equivariant resolutions always exist.

\begin{prop}
\label{equivariant-resolutions}

Let $X$ be a connected ANR homology manifold so that $\mathrm{dim}(X)\geq 4$. Then the following are equivalent.

\begin{enumerate}
    \item $X$ is resolvable.
    \item For any Lie group $G$ that acts on $X$ properly, and with one orbit type, and $\mathrm{dim}(X)-\mathrm{dim}(G)\geq 4$, one can find a manifold $M$ with a $G$-action, and an equivariant isovariant cell-like map $r\colon (M,G)\rightarrow (X,G)$.
\end{enumerate}

\end{prop}
Before proceeding, we recall that a $G$-equivariant map $f\colon (X,G)\rightarrow (Y,G)$ is \textit{isovariant} if $f$ is injective on each orbit. See \cite{palais-classification-of-g-spaces}.
\begin{proof}

Obviously, we can consider $r$ as a resolution to obtian $(2)\implies (1)$. We shall show the reverse implication. Namely, let $r\colon M\rightarrow X$ be a cell-like map. Let $G$ be any Lie group acting on $X$ properly and with one orbit type $(H)$ on $X$. There is no reason for $r$ to be equivariant. We shall explain how to modify $r$ to obtain an equivariant cell-like map. In this case,  $\pi \colon X \rightarrow X/G$ is a $G/H$ fiber bundle; compare \cite[p. 296]{antonyan}. Hence, locally, there exists trivializations $\pi^{-1}(U)\approx U\times G/H$, where $U$ is open in $X/G$. Hence $U\times G/H$ is an ANR. Hence $U$ is an ANR. Since $X/G$ is covered by all such $U$, and being an ANR is a local condition, it follows that $X/G$ is an ANR. This also shows that $X/G$ is a homology manifold. We shall verify that $X/G$ is a resolvable homology manifold. To that end, let $I$ denote Quinn's index. Since $X$ is resolvable and Quinn's obstruction is local, we have that  $1=I(\pi^{-1}(U)) = I(U\times G/H)$.  Moreover,  since $I$ is multiplicative and $G/H$ is a manifold, we have $I(U\times G/H)=I(U)$.Therefore,  $I(X/G)=1.$

Since $X/G$ is a resolvable homology manifold, let $r'\colon M'\rightarrow X/G$ be a resolution. Since $\pi \colon X\rightarrow X/G$ is a fiber bundle, we may consider the pull back $r'^{*}(X)$ and endow it with the canonical $G$ action. Clearly the projection to $X$ is $G$-equivariant; it remains to verify that the obvious map $r'^{*}(X)\rightarrow  X$ serves as a resolution. Standard properties of the pull back guarantee that $r'^{*
}(X)$ is a manifold. Thus it remains to verify that the obvious map is cell-like. This follows from that the fibers of $r'$ are cell-like.

\end{proof}

Next, we recall the elementary properties of the Haar integral. In what follows if $G$ is a topological group, we will denote by $C(G,\mathbb{R})$ to be the space of continuous functions from $G$ to $\mathbb{R}$. For $h\in G$, we define $R_hf\colon G\rightarrow \mathbb{R}$ by $(R_hf)(g)=f(gh)$ and $L_hf\colon G\rightarrow \mathbb{R}$ by $(L_hf)(g)=f(hg)$. 

We recall the the next theorem, see \cite{bredon}.

\begin{thm}
Let $G$ be a compact topological group. Then there exists a real valued function $I\colon C(G,\mathbb{R})\rightarrow \mathbb{R}$ such that.

\begin{enumerate}
    \item $I(f_1+f_2)=I(f_1)+I(f_2)$.
    \item $I(cf)=cI(f)$ for $c\in \mathbb{R}$.
    \item If $f\geq 0$ then $I(f)\geq 0$.
    \item $I(1)=1$.
    \item $I(L_hf)=I(f)=I(R_hf)$ for all $h\in G$.
    \item If $f\geq 0$ and for some $g_0\in G$, $f(g_0)>0$ then $I(f)>0$.
    \item If $f_1\leq f_2$ then $I(f_1)\leq I(f_2)$.
\end{enumerate}
\end{thm}

Before proceeding we recall Hausdorff's metric extension theorem; see \cite{shortproofofhausdorff} for a short proof.

\begin{thm}[Hausdorff's Extension theorem]
Let $X$ be a metrizable space and $A$ a closed subset of $X$. If $d_{A}$ is metric on $A$ compatible with the subspace topology, then there exists a metric $d_{X}$ on $X$ that extends $d_{A}$.
\end{thm}

The next proposition  extends Hausdorff's theorem to the equivariant case.

\begin{prop}
\label{useful-prop}

Let $X$ be a compact metrizable space and $G$ is a compact Hausdorff topological group acting on $X$ by homeomorphisms. Let $A$ be a closed subspace of $X$ that is $G$-invariant. Assume there exists a metric $d_{A}$ on $A$ inducing the subspace topology such that $G$ acts on $(A,d_{A})$ via isometries. Then there exists a metric $d_{X}$ on $X$ such that, with the same action of $G$, $G$ acts  on $(X,d_{X})$ via isometries. Furthermore, $d_{X}$ extends $d_{A}$.

\end{prop}

\begin{proof}

By Hausdorff's extension theorem, there exists a metric $\mathrm{d}$ on $X$ that extends the metric on $A$.  For $x,y\in X$, define $f_{x,y}\colon G\rightarrow \mathbb{R}$ by $f_{x,y}(g)=d(gx,gy)$. Clearly, $f_{x,y}=f_{y,x}$. Now set $d_{X}(x,y)=I(f_{x,y})$.  We will check that $d_{X}$ satisfies the triangle inequality. For $x,y,z\in X$, observe that by the triangle inequality, $f_{x,y}\leq f_{x,z}+f_{z,y}$. Thus, $I(f_{x,y})\leq I(f_{x,z}+f_{z,y})=I(f_{x,z})+I(f_{z,y})$. This implies the triangle inequality. Now for $a_1,a_2\in A$, $d(ga_1,ga_2)=d_{A}(a_1,a_2)$. Thus, $d$ restricts to $d_{A}$ on $A$.

\end{proof}

Let $(X,G)$ be a compact metric space endowed with a $G$-action. Let $(M,G)$ be another such space. Assume $f\colon (M,G)\rightarrow (X,G)$ is a continuous map that is $G$-equivariant. Let $M(f)=M\times [0,1]/(m,1)\sim f(m)$ denote the mapping cylinder of $f$. Then, $G$ acts on $M(f)$ in such a way that if we set $\mathrm{proj}\colon M(f)\rightarrow [0,1]$ to be the projection map, then each $\mathrm{proj}^{-1}(t)$ is $G$-invariant.  This action will be termed the \textit{canonical action on $M(f)$.}

Now we prove theorem \ref{equivariant-moore}.

\begin{proof}[Proof of theorem \ref{equivariant-moore}]
Let $d$ be a metric on $M(f)$ extending the metric on $X$ (cf. \cite[Lemma 50]{alattar-tadmanI}). By Proposition \ref{useful-prop},  there exists a metric $d_{M}$ on $M(f)$ for which the canonical action of $G$ on $M(f)$ acts isometrically and also it extends the metric on $X$.  Observe that for $\delta>0$, there exists a $0<T<1$, such that if $T\leq t \leq 1$, then $d_{M}((x,t),f(m))\leq \delta$; compare \cite[p. 35]{Mooresthesis}. Using this we can construct a sequence $0<t_1\leq t_2\leq t_3\leq ...$ such that $t_i\rightarrow 1$ and $d_{M}((x,t_i),f(x))\leq \frac{1}{i}$ and so that the following holds.  Put $\epsilon_i= \frac{1}{i}$.  Let $\mathrm{proj}\colon M(f)\rightarrow [0,1]$ be the projection map. Let $\omega(t)= (\mathrm{proj}^{-1}(t),d_{M}|)$.  Note that all the $\omega(t)$ have a uniform contractibility function for $t<1$ (cf. \cite[Corollary 52]{alattar-tadmanI}). Define a metric $d_i$ on $M$ by $d_i(m,m')=d_{M}((m,t_i),(m',t_i))$. We will show that $f_i\colon (M,d_i)\rightarrow (X,d)$ is an $\epsilon_i$-isometry; indeed, it clearly suffices to establish the almost distance preserving property: $d(f(m),f(m'))= d_{M}(f(m),f(m'))\leq d_{M}(f(m),(m,t_i))+d_{M}((m,t_i),(m',t_i)+d_{M}(f(m'),(m',t_i)\leq 2\epsilon_i+ d_i(m,m')$.  The reverse inequality is similar. Since $f$ is $G$-equivariant,  the convergence is infact, in the equivariant Gromov--Hausdorff sense.

\end{proof}

We now prove Corollary \ref{equivariant-corollary}

\begin{proof}[Proof of Corollary \ref{equivariant-corollary}]
To prove the corollary, first observe that if a compact Lie group $G$ acts on a compactum $X$ by homeomorphisms, then it is easy to find a metric $d_{X}$ on $X$ so that $G$ acts on $(X,d_{X})$ via isometries (see Proposition \ref{useful-prop} for a more general result). By Proposition \ref{equivariant-resolutions}, there exists a manifold $M$ with a $G$ action and an equivariant cell-like map $f\colon (M,G)\rightarrow (X,G)$. Thus, by the Theorem \ref{equivariant-moore} above, the result follows.

\end{proof}

\printbibliography
\end{document}